\documentclass{article}
\usepackage{amsmath,amsthm,amsfonts,amssymb,amscd}
\usepackage{enumitem}
\usepackage{mathdots}
\usepackage[top=2cm, bottom=2.5cm, left=2.5cm, right=2.5cm]{geometry}
\usepackage{authblk}
\newtheorem{theorem}{Theorem}[section]
\newtheorem{lemma}{Lemma}[section]
\newtheorem{corollary}{Corollary}[section]

\usepackage[colorlinks=true]{hyperref}

\usepackage{cleveref}

\title{Permutations avoiding $132$ under iteration of the fundamental bijection}
\author[1]{Christopher Tran}
\affil[1]{School of Mathematics and Statistics, The University of Melbourne, VIC 3010, Australia}

\begin{document}
	\maketitle 
	
	\begin{abstract}
		The fundamental bijection $\theta:\mathcal{S}_n \to \mathcal{S}_n$ takes as input a permutation $\pi \in S_n$, and returns as output the permutation $\theta(\pi) \in S_n$ whose one-line form matches the standard cycle form of $\pi$. In this paper, we enumerate permutations $\pi \in \mathcal{S}_n$ with the property that $\pi$ and its first $k$ iterations ($k \geq 2$) under $\theta$ all avoid the pattern $132$. 
	\end{abstract}	
	
	\section{Introduction} \label{sec:intro}
    A significant amount of research has been undertaken into \emph{pattern-avoiding permutations}, the enumeration and description of permutations which \emph{avoid} certain patterns. (The concept of pattern avoidance as relevant to this paper is described in \Cref{sec:notprelim}, although other kinds of patterns have also been investigated). 
    
	In this paper, we look at pattern avoidance and how it relates to the fundamental bijection (described in \cite[page 30]{stanley}, and also in \Cref{sec:notprelim} of this paper). The enumeration of permutations with the property that $\pi$ and its first $k$ iterations ($k \geq 1$) under $\theta$ all avoid the pattern $\sigma$ for some $\sigma \in \mathcal{S}_3$ has been completed in \cite{fundamental}, save for the case $\sigma = 132$.
	
	In this paper, we resolve this final case, and thus complete the enumeration of such permutations. We first begin with a survey of useful results from the case $k=1$ which have been previously established in \cite{fundamental} (\Cref{sec:notprelim}). We then apply these results to resolve the case $k \geq 3$ (\Cref{sec:kgeq3}). As preparation for the case $k=2$, we summarise the useful results from the $k=1$ case as a single classification of valid permutations in this case. (\Cref{sec:paradigm}). We then use this classification in two different forms to resolve the case $k=2$ (\Cref{sec:keq2}).

	\section{Notation and preliminaries} \label{sec:notprelim}
	We will rely on the following two notations for permutations:
	\begin{enumerate}
		\item The \emph{one-line} notation, $\pi = \pi(1)\pi(2)\dots\pi(n)$, e.g. the element of $\mathcal{S}_5$ which swaps $1$ and $3$ but fixes all other points is $32145$. 
		\item The \emph{standard cycle form}, where we write permutations as products of disjoint cycles (including any fixed points), with cycles written with their largest elements first and ordered with these largest elements in increasing order. For example, $326451 = (2)(4)(5)(6 \ 1 \ 3)$. 
	\end{enumerate}
	
	The \emph{fundamental bijection} $\theta: \mathcal{S}_n \to \mathcal{S}_n$ is defined as follows in \cite{stanley}: for a permutation $\pi \in \mathcal{S}_n$, we define $\theta(\pi)$ as the permutation which arises when the standard cycle form of $\pi$ is stripped of its parentheses and interpreted as one-line notation. For example, taking $326451 = (2)(4)(5)(6 \ 1 \ 3)$, stripping the right-hand side of its parentheses yields $245613$, so $\theta(326451) = 245613$. 
	
	A pattern of length $k$ is a strict total order of size $k$ on a subset of the entries of some permutation, and is denoted by the element of $\mathcal{S}_k$ whose elements obey the same order. For example, the pattern $132$ is found in the permutation $5\underline{14}3\underline{2}$ because $142$ is sorted the same way as $132$. If a permutation $\pi$ does not contain a pattern $\sigma$, it is said to \emph{avoid} $\sigma$. 
	
	For a positive integer $k \geq 1$, we denote by $\mathcal{T}_n^k(\sigma)$ the set of permutations $\pi \in \mathcal{S}_n$ which have the property that for each integer $0 \leq m \leq k$, $\theta^m(\pi)$ avoids $\sigma$, and its cardinality by $t_n^k(\sigma)$. 
	
	Given $\pi \in \mathcal{S}_n$, we denote by $\pi^c$ the \emph{complement} of $\pi$, which is obtained by replacing (for each $1 \leq i \leq n$) the number $i$ in the one-line notation for $\pi$ with the number $n-i+1$ for each $1 \leq i \leq n$. For example, if $\pi = 326451$ then $\pi^c = 451326$. We denote by $\pi^r$ the \emph{reverse} of $\pi$ obtained by reading the one-line notation of $\pi$ backwards. For example, if $\pi = 326451$ then $\pi^r = 154623$. Then, the reverse complement $\pi^{rc}$ is the reverse of the complement of $\pi$. Notably, since $\pi(a)=b$ implies $\pi^{rc}(n+1-a)=n+1-b$, if $\pi$ is expressed in (standard) cycle form, taking the complements of each entry results in a cycle form of $\pi^{rc}$; we will refer to this as taking the complement of the cycle form.  
    
    We will also apply these terms to sets of permutations: the reverse $S^r$, complement $S^c$ and reverse complement $S^{rc}$ of a set $S$ of permutations are taken to be the sets obtained by applying the respective operation to each permutation in $S$. Notably, as each of these operations is clearly a bijection on $\mathcal{S}_n$, the reverse, complement, and reverse complement of $S$ have $|S|$ elements as well. (Similarly, we will speak of the inverse of a set $S$ of permutations $S^{-1}$.)

    Given two permutations $\pi \in \mathcal{S}_n$ and $\tau \in \mathcal{S}_m$, the \emph{direct sum} $\pi \oplus \tau$ is a permutation in $\mathcal{S}_{n+m}$ defined by \[(\pi \oplus \tau)(x) = \begin{cases} \pi(x) & 1 \leq x \leq n \\ \tau(x-n)+n & n+1 \leq x \leq n+m \end{cases}\] and representing concatenating $\pi$ before $\tau$ (with all elements of $\pi$ less than all elements of $\tau$). We will use the fact that $\theta$ commutes with direct sums, as shown in \cite[Lemma 2.1]{fundamental}. 

    We will use $\iddots$ and $\ddots$ within either permutation notation described above to indicate that the elements not shown (of which there may be none) are in increasing or decreasing order (respectively), and $\dots$ to imply merely that there are elements not shown. 
	
	We require the following four results, which follow directly from results in \cite{cyclic} and \cite{fundamental}. 
	
	\begin{lemma}\label{lemma:paradigm1}
		If $\pi \in \mathcal{T}_n^1(132)$, then (at least) one of the following statements is true: 
		\begin{enumerate}[label=(\arabic*)]
			\item $\pi$ is cyclic;
			\item $\pi(n)=n$;
			\item $\pi(n)=1$ and $\pi(1)=n$. 
		\end{enumerate}
	\end{lemma} 
	
	\begin{proof}
		Proven in the course of the proof of \cite[Theorem 3.2]{fundamental}, following from \cite[Lemma 3.3]{fundamental}.
	\end{proof}
	
	\begin{lemma}\label{lemma:paradigm2}
		If $\pi \in \mathcal{T}_n^1(132)$ is cyclic, then either $\pi = (n \ 1 \ 2 \ \iddots \ n-1)$, a special permutation we will denote by $\alpha_n$, or $\pi(1)=n$; if $\pi(1)=n$ and $n \geq 3$, then either $\pi(n)=n-1$ or $\pi(n-1) = 1$.
	\end{lemma} 

	\begin{proof}
        In the following, the $1$-leading cyclic form of a cyclic permutation refers to the convention used in \cite{cyclic}: if $\pi \in \mathcal{S}_n$ is a cyclic permutation, then its $1$-leading cyclic form is its expression in cyclic notation that begins with $1$. 
    
        First suppose $n \geq 5$. Let $A_n$ be the set of cyclic permutations $\psi$ satisfying that $\psi$ avoids $213$ and whose $1$-leading cycle form also avoids $213$. Then by \cite[Lemma 3.11]{cyclic} (whose proof only relies on $n \geq 5$), we know that if $\psi \in A_n$, then the following holds:
		\begin{itemize}
			\item If $\psi(1)=2$, then $\psi = 23\iddots n1$, and 
			\item If $\psi(1)=n$, then either $\psi(2)=1$ or $\psi(n)=2$.
		\end{itemize}
		(In \cite[Lemma 3.1]{cyclic}, it is proven that $\psi(1) \in \{2, n\}$.)
		
		Now consider the proof of \cite[Theorem 5.1]{cyclic}, which demonstrates that $A_n^{-1}$ consists precisely of the cyclic permutations which avoid $213$ and whose $1$-leading cyclic form also avoids $312$. Therefore, if $\phi$ is a cyclic permutation which avoids $213$ and whose $1$-leading cycle form avoids $312$, since $\phi = \psi^{-1}$ for some $\psi \in A_n$, either $\phi(2)=1$ and $\phi = n 1 2 \iddots (n-1)$, or $\phi(n)=1$ and either $\phi(1)=2$ or $\phi(2)=n$. 
        
        Then, as in the proof of \cite[Lemma 3.4]{fundamental}, we consider $(A_n^{-1})^{rc}$. Since the reverse complement is the complement of the cycle form, the reverse complement of $A_n^{-1}$ consists exactly of the permutations $\pi = \phi^{rc}$ for some $\phi \in A_n^{-1}$, i.e. the cyclic permutations $\pi$ which avoid $132$ and whose standard cycle form avoids $132$ (since a $1$-leading cycle form becomes a standard cycle form upon taking its complement). Therefore $(A_n^{-1})^{rc}$ is exactly equal to the set of cyclic permutations in $ \mathcal{T}_n^1(132)$, and so if $\pi \in \mathcal{T}_n^1(132)$ is cyclic, then, writing $\pi = \phi^{rc}$ for some $\phi \in A_n^{-1}$, we can see that either $\pi(n-1)=n$ and $\pi = 2 3 \iddots n 1 = (n \ 1 \ 2 \ \iddots \ n-1)$, or $\pi(1)=n$ and either $\pi(n)=n-1$ or $\pi(n-1)=1$. 
        
        For $n < 5$, it suffices to be exhaustive as follows:

        \begin{enumerate}
            \item The only permutation in $\mathcal{T}_1^1(132)$ is $\pi = (1)$, which is cyclic; it satisfies the conclusion of \Cref{lemma:paradigm2} as $\pi(1)=1$.
            \item The only cyclic permutation in $\mathcal{T}_2^1(132)$ is $\pi = (2 \ 1)$, which satisfies the conclusion of \Cref{lemma:paradigm2} as $\pi=\alpha_2$. 
            \item The only cyclic permutations in $\mathcal{T}_3^1(132)$ are $(3 \ 1 \ 2)$ and $(3 \ 2 \ 1)$, both of which satisfy the conclusion of \Cref{lemma:paradigm2} (the former is $\alpha_3$, and the latter has $\pi(1)=3$, $\pi(3)=2$.)
            \item The only cyclic permutations in $\mathcal{T}_4^1(132)$ are $(4 \ 1 \ 2 \ 3)$, $(4 \ 2 \ 3 \ 1)$, $(4 \ 3 \ 2 \ 1)$ (as $(4 \ 1 \ 3 \ 2)$, $(4 \ 2 \ 1 \ 3) = 3142$, and $(4 \ 3 \ 1 \ 2) = 2413$ do not avoid $132$); the first is $\alpha_3$, and the other two have $\pi(1)=4$ and $\pi(4)=3$ or $\pi(3)=1$. 
        \end{enumerate}
	\end{proof}
	
	\begin{lemma}\label{lemma:paradigm4}
		If $\pi \in \mathcal{T}_n^1(132)$ is cyclic and $\pi(1)=n$, $\pi(n)=n-1$, deleting the $n$ (in standard cycle notation) yields a cyclic element of $\mathcal{T}_{n-1}^1(132)$, and such elements except $\alpha_{n-1}$ are attainable in this fashion. 
	\end{lemma}
	
	\begin{proof}
        Recall $A_n$ from the proof of \Cref{lemma:paradigm2}. Then in the proof of \cite[Lemma 3.12]{cyclic}, it is shown that if we define the sets $B_n := \{\psi \in A_n: \psi(1)=n, \psi(2)=1\}$ and $C_n := \{\psi \in A_n: \psi(1)=n\}$, then $|B_n|=|C_{n-1}|$, as evidenced by a bijective correspondence obtained by deleting $1$ from $\psi$ in (any) cycle form (and shifting all numbers down by $1$). 

        Then, we know that there is a bijective correspondence between $(B_n^{-1})^{rc}$ and $(C_n^{-1})^{rc}$: if $\psi \in B_n$ maps to $\psi' \in C_n$, then deleting $1$ from $\psi^{-1} \in B_n^{-1}$ will yield $\psi'^{-1} \in C_n^{-1}$. Since the reverse complement is the complement of the cycle form, we hence know that deleting the $n$ from $(\psi^{-1})^{rc} \in (B_n^{-1})^{rc}$ will yield $(\psi'^{-1})^{rc} \in (C_n^{-1})^{rc}$. 

        Much like the proof of \Cref{lemma:paradigm2}, we can see that $B_n^{-1}$ consists of permutations $\phi \in A_n^{-1}$ with $\phi(n)=1$, $\phi(1)=2$, and $(B_n^{-1})^{rc}$ consists of permutations $\pi \in (A_n^{-1})^{rc}$ with $\pi(1)=n$ and $\pi(n)=n-1$. Similarly, we can see that $C_n^{-1}$ consists of permutations $\phi' \in A_{n-1}^{-1}$ with $\phi'(n-1)=1$, so $(C_n^{-1})^{rc}$ consists of permutations $\pi' \in (A_{n-1}^{-1})^{rc}$ with $\pi'(1)=n-1$. 
        
        Now by \Cref{lemma:paradigm2}, $(C_n^{-1})^{rc}$ consists of all elements of $\mathcal{T}_{n-1}^1(132)$ except $\alpha_{n-1}$. 
	\end{proof}
	
	\begin{lemma}\label{lemma:paradigm5}
		If $\pi \in \mathcal{T}_n^1(132)$ is cyclic and $\pi(1)=n$, $\pi(n-1)=1$, then by deleting the $n-1$ and $1$ (in standard cycle notation), and shifting all values down by $1$ (except $n \to n-2$), one obtains a cyclic element of $\mathcal{T}_{n-2}^1(132)$, and all such elements are attainable in this fashion. 
	\end{lemma}
	
	\begin{proof}
        Again recall $A_n$ from the proof of \Cref{lemma:paradigm2}. Then \cite[Lemma 3.4]{cyclic} demonstrates that $D_n := \{\psi \in A_n: \psi(1)=n, \psi(n)=2\}$ is in bijective correspondence with $A_{n-2}$, and the bijection is to delete $n$ and $2$ from any cycle form of a permutation $\psi \in A_n$ and shift down all terms other than $1$ to obtain its image $\psi' \in A_{n-2}$. 

        Once again, we will take inverses and reverse complements. We establish a bijective correspondence between $(D_n^{-1})^{rc}$ and $(A_{n-2}^{-1})^{rc}$. Firstly, if $\psi \in D_n$ maps to $\psi' \in A_{n-2}$ by deleting $n$ and $2$, then $\psi^{-1} \in D_n^{-1}$ will map to $\psi'^{-1} \in A_{n-2}^{-1}$ by the same operation. Secondly, since the reverse complement is the complement of the cycle form, we know that deleting $1$ and $n-1$ and shifting all values down by $1$ (except $n \to n-2$) will map $(\psi^{-1})^{rc} \in (D_n^{-1})^{rc} \to (\psi'^{-1})^{rc} \in (A_{n-2}^{-1})^{rc}$. 

        Again, much like the proof of \Cref{lemma:paradigm2}, we can see that $D_n^{-1}$ consists of permutations $\phi \in A_n^{-1}$ with $\phi(n)=1$ and $\phi(2)=n$, and then that $(D_n^{-1})^{rc}$ consists of permutations $\pi \in (A_n^{-1})^{rc}$ with $\pi(1)=n$ and $\pi(n-1)=1$. Since $(A_{n-2}^{-1})^{rc}$ consists exactly of the cyclic elements of $\mathcal{T}_{n-2}^1(132)$ (as seen in the proof of \Cref{lemma:paradigm2}), we have hence established the desired bijection. 

	\end{proof}

    Note that there are (other than $\alpha_n$) two classes of cyclic permutations $\pi \in \mathcal{T}_n^1(132)$, those taking the form $(n \ n-1 \ \dots \ 1)$ (i.e. $\pi(n)=n-1$, $\pi(1)=n$ and those taking the form $(n \ \dots \ n-1 \ 1)$ (i.e. $\pi(n-1)=1$, $\pi(1)=n$), by \Cref{lemma:paradigm2}. We will refer to these as ``type $(n \ n-1 \ \dots \ 1)$ and ``type $(n \ \dots \ n-1 \ 1)$''. 
	
	\section{The case $k \geq 3$} \label{sec:kgeq3}
	
	\begin{lemma}\label{lemma:cyclen1}
		Let $n \geq 3$. Suppose $\pi \in \mathcal{T}_n^2(132)$, and $\pi$ contains the cycle $(n \ 1)$. Then $\pi = (2)(3) \iddots (n-1)(n \ 1)$. 
	\end{lemma}
	
	\begin{proof}
		We observe that $\theta(\pi)(n-1) = n$ and $\theta(\pi)(n) = 1$. This means that the last cycle in $\theta(\pi)$ takes the form $(n \ 1 \ \dots \ n-1)$. Unless this is the only cycle (i.e. $\theta(\pi)$ is cyclic), any element of a preceding cycle will form a $132$ with $n$ and $n-1$ in $\theta^2(\pi)$, so for $\theta^2(\pi)$ to also be $132$-avoiding in this case, $\theta(\pi)$ must be cyclic. 
		
		But then in order to avoid a $132$-pattern starting at $1$, the elements represented by $\dots$ must in fact be increasing, and so $\theta(\pi) = (n \ 1 \ \iddots \ n-1)$, which gives $\pi = (2)(3)\iddots (n-1)(n \ 1)$, as required.
	\end{proof}
	
	\begin{lemma}\label{lemma:cyclickgeq3}
		Let $n \geq 3$. Suppose $\pi \in \mathcal{T}_n^3(132)$ is cyclic. Then it must take one of the following two forms:
		\begin{itemize}
			\item $\alpha_n = 2 \ 3 \ \iddots \ n \ 1 = (n \ 1 \ 2 \ \iddots \ n-1)$; or
			\item $\beta_n = n \ 3 \ \iddots n-1 \ 1 \ 2 = (n \ 2 \ 3 \ \iddots \ n-1 \ 1)$.
		\end{itemize}
	\end{lemma}
	
	\begin{proof}
		By \Cref{lemma:paradigm1,lemma:paradigm2} we know that unless $\pi = \alpha_n$, it takes the form $(n \ n-1 \ \dots \ 1)$ or $(n \ \dots \ n-1 \ 1)$. Assume then that $\pi \neq \alpha_n$: then we know that $\theta(\pi)$ contains the cycle $(n \ 1)$. We can now apply \Cref{lemma:cyclen1} to $\theta(\pi)$ to get that $\theta(\pi) = (2)(3) \iddots (n-1)(n \ 1) = n \ 2 \ 3 \ \iddots \ n-1 \ 1$, which necessarily implies that $\pi = \beta$. 
	\end{proof}
	
	\begin{lemma}\label{lemma:alphabetacalc}
		Let $n \geq 4$. Then $\alpha_n \in \mathcal{T}_n^3(132) \backslash \mathcal{T}_n^4(132)$ and $\beta_n \in \mathcal{T}_n^5(132) \backslash \mathcal{T}_n^6(132)$. 
	\end{lemma}
	
	\begin{proof}
		Observe that $\theta(\beta_n) = n \ 2 \ 3 \ \iddots \ n-1 \ 1 = (2)(3) \iddots (n-1)(n \ 1)$, and so $\theta^2(\beta_n) = \alpha_n$; it hence suffices to prove the first proposition. 
		
		We see that $\theta(\alpha_n) = n \ 1 \ 2 \ \iddots \ n-1 = (n \ n-1 \ \dots \ 2 \ 1)$, and so $\theta^2(\alpha_n) = n \ n-1 \ \ddots \ 2 \ 1$. If $n$ is odd then \[\theta^2(\alpha_n) = \left(\frac{n+1}2\right)\left(\frac{n+3}2 \ \frac{n-1}2\right) \dots (n \ 1),\] while if $n$ is even then \[\theta^2(\alpha_n) = \left(\frac{n+2}2 \ \frac{n}2\right) \left(\frac{n+4}2 \ \frac{n-2}2\right) \dots (n \ 1)\] (where in both cases, the first elements of the cycles form an arithmetic progression of common difference $1$, and the last elements of the cycles form an arithmetic progression of common difference $-1$.) 

        In either case, the cycles of $\theta^2(\alpha_n)$ are of length at most $2$; their first entries are the $\left \lceil \frac{n}2 \right\rceil$ elements of $[n]$ in increasing order, and their second entries (except that the first cycle may only have one entry) are the $\left \lfloor \frac{n}2 \right\rfloor$ smallest elements of $[n]$ in decreasing order. Therefore, letting $\pi = \theta^3(\alpha_n)$, if $p \in [n]$, then the entries $\pi(i)$ for $i > p$ which are greater than $\pi(p)$ come in increasing order (being the first elements of cycles after $p$'s cycle). Hence $\theta^3(\alpha_n)$ does not contain any $132$ patterns which start with $p \mapsto \pi(p)$. Since $p$ was arbitrary, we hence know that $\theta^3(\alpha_n)$ is $132$-avoiding, and so $\alpha_n \in \mathcal{T}^3(132)$. 

		On the other hand, to confirm that $\alpha_n \notin \mathcal{T}_n^4(132)$, we must delineate into cases based on the value of $n$ modulo $4$:
		
		\begin{itemize}
			\item If $n=4k$, then $\theta^3(\alpha_n) = 2k+1 \ 2k \ 2k+2 \ 2k-1 \ \dots \ 4k \ 1$. When $k \geq 2$, we see that $4k-2 \mapsto 2 \mapsto 2k \mapsto k+1$ (and all of these numbers are different since $2 < k+1 < 2k < 4k-2$); in particular, $4k-2$ is the largest of the four values, so these entries will appear consecutively in the standard cycle form of $\theta^3(\alpha_n)$ (since cycles are written with the largest element first). But $2$, $2k$, $k+1$ is a $132$-pattern, so $\theta^4(\alpha_n)$ does not avoid $132$.
			\item If $n=4k+1$, then $\theta^3(\alpha_n) = 2k+1 \ 2k+2 \ 2k \ \dots \ 4k+1 \ 1$. We see that $4k+1 \mapsto 1 \mapsto 2k+1 \mapsto k+1$, and all four of these numbers are different, with $4k+1$ largest. Hence they appear consecutively in $\theta^4(\alpha_n)$, with $1$, $2k+1$, $k+1$ a $132$-pattern. 
			\item If $n=4k+2$, then $\theta^3(\alpha_n) = 2k+2 \ 2k+1 \ 2k+3 \ 2k \ \dots \ 4k+2 \ 1$. We see that $4k+2 \mapsto 1 \mapsto 2k+2 \mapsto k+1$, with all four numbers different and $4k+2$ largest. Hence they appear consecutively in $\theta^4(\alpha_n)$, with $1$, $2k+2$, $k+1$ a $132$-pattern. 
			\item If $n=4k+3$, then $\theta^3(\alpha_n) = 2k+2 \ 2k+3 \ 2k+1 \ \dots \ 4k+3 \ 1$. When $k \geq 2$, we see that $4k+1 \mapsto 2 \mapsto 2k+3 \mapsto k+1$, and all four of these numbers are different with $4k+1$ largest. Hence they appear consecutively in $\theta^4(\alpha_n)$, with $2$, $2k+3$, $k+1$ a $132$-pattern. 
		\end{itemize}
		Lastly, we handle the cases $n=4$ (i.e. $n=4k$, $k=1$) and $n=7$ (i.e. $n=4k+3$, $k=1$). For $n=4$, $\theta^3(\alpha_n) = 3241$, so $\theta^4(\alpha_n) = 2413$ contains $243$; for $n=7$, $\theta^3(\alpha_n) = 4536271$, so $\theta^4(\alpha_n) = 3527146$ contains $376$. 
	\end{proof}
	
	\begin{theorem}\label{thm:kgeq3}
		For $n \geq 3$, we have \[t_n^k(132) =\begin{cases} 3n-4, & k=3 \\ 2n-1, & k=4 \\ n+2, & k=5 \\ 5, & k \geq 6 \end{cases}\]
	\end{theorem}	
	
	\begin{proof}
		By considering \cite[Lemma 3.3]{fundamental} and following the proof of \cite[Theorem 3.2]{fundamental}, we know that the permutations $\pi \in \mathcal{T}^1_n(132)$ fall into three classes: either $\pi(n)=n$, $\pi$ contains the cycle $(n \ 1)$, or $\pi$ itself is cyclic. We now determine inclusion into $\mathcal{T}_n^k(132)$ (for $k \geq 3$) of each of these classes. 
		
		\begin{itemize}
			\item If $\pi(n) = n$, then $\theta^k(\pi)(n)=n$ for all $k \geq 1$, and this $n$ cannot affect $132$-avoidance, so $\pi \in \mathcal{T}_n^k(132)$ if and only if $\pi' \in \mathcal{T}_{n-1}^k(132)$, where $\pi = \pi' \oplus 1$. 
			\item If $\pi$ contains the cycle $(n \ 1)$, by \Cref{lemma:cyclen1} we see that $\pi \notin \mathcal{T}_n^2(132)$ unless $\pi = \theta^{-1}(\alpha_n)$. This permutation (by \Cref{lemma:alphabetacalc}) is in $\mathcal{T}_n^4(132) \backslash \mathcal{T}_n^5(132)$. 
			\item If $\pi$ is cyclic, by \Cref{lemma:cyclickgeq3}, $\pi \in \{\alpha_n, \beta_n\}$. 
		\end{itemize}

		Putting this information together gives that the permutations of $\mathcal{T}_n^k(132)$ (for $n \geq 4$ and $k \geq 3$) are exactly those obtained by taking a direct sum of a permutation in $\mathcal{T}_{n-1}^k(132)$ with $1 \in \mathcal{S}_1$, plus $\pi = \alpha_n$ for $k=3$, $\pi = \theta^{-1}(\alpha_n)$ for $k \in \{3, 4\}$ and $\pi = \beta_n$ for $k \in \{3, 4, 5\}$. It follows that for $n \geq 4$ and $k \geq 3$, we have \[t_n^k(132) - t_{n-1}^k(132) = \begin{cases} 3 & k = 3 \\ 2 & k = 4 \\ 1 & k = 5 \\ 0 & k \geq 6 \end{cases}\]
		
		It remains to observe that for $n=3$, the only permutation which is not $132$-avoiding is $132$, which is a fixed point of $\theta$, so the other five are contained in $\mathcal{T}_3^k(132)$ for all $k \geq 1$. Therefore $\mathcal{T}_3^k(132) = 5$ for all $k \geq 1$; now applying the recurrences obtained above yields the desired result.
	\end{proof}
	
	\section{The cyclic paradigm} \label{sec:paradigm}
	The goal of this section is to summarise the recursive structure implied by \Crefrange{lemma:paradigm1}{lemma:paradigm5} in a single statement. For ease of notation, we will write $\mathcal{T}_n(132) := \mathcal{T}_n^1(132)$. 
	
	\begin{theorem}\label{thm:paradigm}
		The cyclic permutations in $\mathcal{T}_n(132)$ other than $\alpha_n$ are exactly those whose standard cycle notation is of the form $(\mathcal{D} \ \mathcal{I} \ \mathcal{A})$, where:
		\begin{enumerate}
			\item The part $\mathcal{D}$ consists of a non-empty decreasing sequence, $(a_i)_{i=1}^s$, with $a_1=n$,
			\item The part $\mathcal{I}$ consists of a non-empty arithmetic progression $b$, $b+1$, $\dots$, $c$, with $c < a_s$, and
			\item The part $\mathcal{A}$ is either empty, or consists of alternation between an increasing sequence $\mathcal{X} = (x_i)_{i=1}^\ell$ and a decreasing sequence $\mathcal{Y} = (y_i)_{i=1}^\ell$, with $y_1 < b \leq c < x_1$.
		\end{enumerate}
		with the extra stipulation that if $b \neq c$, then $x_1 = c + 1$ (in particular, $\ell \geq 1$). 
	\end{theorem}
	
	\begin{proof}
        The proof is by induction on $n$. Let us first consider some small cases: for $n=1$, the only cyclic permutation is $(1) = \alpha_1 \in \mathcal{T}_1(132)$; for $n=2$, the only cyclic permutation is $(2 \ 1) = \alpha_2 \in \mathcal{T}_2(132)$; for $n=3$, the only cyclic permutations are $(3 \ 1 \ 2)$ (which is $\alpha_3$), and $(3 \ 2 \ 1)$, which has $\mathcal{D} = 3 \ 2$, $\mathcal{I} = 1$ (i.e. $b=c=1$), and $\mathcal{A}$ empty; both are in $\mathcal{T}_n(132)$. For $n=4$, there are six cyclic permutations to consider:

        \begin{itemize}
            \item For $4123 = (4 \ 3 \ 2 \ 1) \in \mathcal{T}_4(132)$, $\mathcal{D} = 4 \ 3 \ 2$, $\mathcal{I}=1$ and $\mathcal{A}$ is empty. 
            \item For $2413 = (4 \ 3 \ 1 \ 2) \notin \mathcal{T}_4(132)$, we see that if we could write this in the form $(\mathcal{D} \ \mathcal{I} \ \mathcal{A})$, then we would be forced to have $\mathcal{D} = 4 \ 3$, and then $\mathcal{I}$ has to be $1 \ 2$ (since the part $\mathcal{A}$ has an even length); but then $b \neq c$, and so $\ell = 0$ fails the final stipulation. 
            \item For $3142 = (4 \ 2 \ 1 \ 3) \notin \mathcal{T}_4(132)$, we see that if we could write this in the form $(\mathcal{D} \ \mathcal{I} \ \mathcal{A})$, then since $c < a_s$, we cannot have $\mathcal{I}=3$, and $\mathcal{I}$ must be length $1$ (there are no arithmetic progressions of common difference $1$ of length at least $2$), so since $\mathcal{A}$ has even length, we must have $\mathcal{D}=4$, $\mathcal{I}=2$, but then $\mathcal{A} = 1 \ 3$ does not have $y_1 < b = c < x_1$. 
            \item For $4312 = (4 \ 2 \ 3 \ 1) \in \mathcal{T}_4(132)$, $\mathcal{D}=4$, $\mathcal{I}=2$ and $\mathcal{A} = 3 \ 1$. 
            \item For $3421 = (4 \ 1 \ 3 \ 2) \notin \mathcal{T}_4(132)$, we see again that $\mathcal{I}$ is length $1$ and cannot be the final $2$, so it must be $1$: but then $\mathcal{A} = 3 \ 2$ does not have $y_1 < b = c < x_1$. 
            \item The permutation $2341 = (4 \ 1 \ 2 \ 3)$ is $\alpha_4 \in \mathcal{T}_4(132)$. 
        \end{itemize}

        For $n \geq 5$ we will use induction. Suppose that the conclusion of \Cref{thm:paradigm} holds for all $n \leq d$, where $d \geq 4$ is some positive integer. We will show it is true for $m=d+1$. 
        
        Firstly, let $\pi = (p_1 \ p_2 \ \dots \ p_m) \in \mathcal{T}_m(132)$ be cyclic: we show that $\pi$ can be taken in the given form. By \Cref{lemma:paradigm2}, assuming that $\pi \neq \alpha_m$, $p_1 = m$ and $p_m = 1$. Now by \Cref{lemma:paradigm2}, $m-1 \in \{p_2, p_{m-1}\}.$ If $p_2 = m-1$, by \Cref{lemma:paradigm4}, $(p_2 \ \dots \ p_m) \in \mathcal{T}^2_k(132)$ is cyclic, and so by the inductive hypothesis takes the form prescribed in \Cref{thm:paradigm}: let $(p_2 \ \dots \ p_m) = (\mathcal{D}' \ \mathcal{I}' \ \mathcal{A}')$. Then if we take $\mathcal{D} = m \cup \mathcal{D}'$, $\mathcal{I} = \mathcal{I}'$ and $\mathcal{A}=\mathcal{A}'$, it is clear that all of the conditions are met, and so $\pi$ can be expressed in the stipulated form. 
        
        On the other hand, if $p_{m-1} = m-1$, then we know by \Cref{lemma:paradigm5} that $(p_1 - 2 \ p_2 - 1 \ \dots \ p_{m-2} - 1) \in \mathcal{T}_{d-1}(132)$, so it takes the form $(\mathcal{D}' \ \mathcal{I}' \ \mathcal{A}')$ (writing $b'$ and $c'$ instead of $b$ and $c$) by the inductive hypothesis; let $\mathcal{A}'$ consist of the alternating sequences $\mathcal{X}' = (x_i')_{i=1}^{\ell'}$ and $\mathcal{Y}' = (y_i')_{i=1}^{\ell'}$. If $\ell'=0$, then by the inductive hypothesis, $b' = c'$, and $c' < a_s$, and $\mathcal{D}'$ and $\mathcal{I}'$ taken together constitute $\{1, 2, \dots, m-2\}$. So $(\mathcal{D}' \ \mathcal{I}' \ \mathcal{A}') = (m-2 \ m-1 \ \ddots \ 1)$ and so $(p_1 \ \dots \ p_m) = (m \ m-2 \ \ddots \ 2 \ m-1 \ 1)$, wherein we can easily take $\mathcal{D} = m \ m-2 \ \dots \ 3$, $\mathcal{I}=2$, $\mathcal{A} = m-1 \ 1$, meeting the conditions as $b=c$ so the extra stipulation is irrelevant. 

        If $\ell' \geq 1$, then we take $\mathcal{D}$ to be $\mathcal{D}'$ shifted up by $1$, except that the initial $m-2$ is shifted up by two to $m$, $\mathcal{I}$ to be $\mathcal{I}'$ shifted up by $1$, and $\mathcal{A}$ to be $\mathcal{A}'$ shifted up by $1$ and with $m-1 \ 1$ appended at the end as $x_{\ell' + 1} \ y_{\ell' + 1}$ (so $\ell=\ell'+1$.) This clearly satisfies the three numbered conditions of \Cref{thm:paradigm}; since $\mathcal{I}$ is a shift of $\mathcal{I'}$, $b \neq c$ in $\mathcal{I}$ iff $b' \neq c'$ in $\mathcal{I'}$, and if $b \neq c$ in $\mathcal{I}'$, we know from the inductive hypothesis that $x_1' = c' + 1$; definitionally, $x_1 = x_1' + 1$ and $c = c + 1$, so $x_1 = c + 1$ still, and so the extra stipulation is satisfied. 

        Now, consider some permutation $\pi = (\mathcal{D} \ \mathcal{I} \ \mathcal{A})$; we show that it belongs to $\mathcal{T}_m(132)$. Recall that $a_1=m$. Let us first consider which term could be $1$. Since $b < \dots < c < a_s < \dots < a_1$ and $y_\ell < \dots < y_1 < x_1 < \dots < x_\ell$ (if $\ell \geq 1$), the only candidates are $b$ and $y_\ell$. If $b=1$, then $y_1 < b$ is impossible, so $\ell=0$. Hence $b = c = 1$ by the extra stipulation of \Cref{thm:paradigm}, and so $\pi = (m \ m-1 \ \dots \ 1)$. Otherwise, $y_\ell=1$ implies that $\pi$ ends in a $1$ anyway, so either way we have $\pi = (m \ \dots \ 1)$. 
        
        Now let us consider which term could be $m-1$. Recall that $a_1=m$, so that $m-1$ is the next largest term. If $m-1 \in \mathcal{D}$, then it must be $a_2$ (since $a_2 > a_i$ for $i > 2$). If $m-1 \in \mathcal{I}$, then since $c$ is the largest element of $\mathcal{I}$, we must have $c = m-1$; then since $c < a_s$, $s=1$; note that there are now no options for $x_1 > c$, and so we must have $\ell = 0$; hence $\pi = (m \ 1 \ \iddots \ m-1) = \alpha_m$, which we can set aside. If $m-1 \in \mathcal{A}$, since $y_\ell < \dots < y_1 < x_1 < \dots < x_\ell$ it must be $x_\ell$. Putting it all together, we have proven that if $\pi$ is not $\alpha_m$, then $\pi$ either takes the form $(m \ m-1 \ \dots \ 1)$ or $(m \ \dots \ m-1 \ 1)$ (and $\ell \geq 1$). 

        If $\pi$ takes the form $(m \ m-1 \ \dots \ 1)$, i.e. $a_2=m-1$, then by considering $\pi' = (\mathcal{D}' \ \mathcal{I} \ \mathcal{A})$ where $\mathcal{D}'$ is $\mathcal{D}$ less the $m$ at the start, then $\pi'$ satisfies the conditions of \Cref{thm:paradigm} (since now $a'_1 = m-1$, where $\mathcal{D}' := a'_1 \ \dots \ a'_{s-1}$), so $\pi' \in \mathcal{T}_d(132)$ by the inductive hypothesis, and it ends in $1$ so it is not $\alpha_d$. Therefore, by the second part of \Cref{lemma:paradigm4}, $\pi \in \mathcal{T}_m(132)$. 

        If $\pi$ takes the form $(m \ \dots \ m-1 \ 1)$, i.e. $x_\ell = m-1$, then consider $\pi' = (\mathcal{D}' \ \mathcal{I}' \ \mathcal{A}')$, where $\mathcal{D}' = (a'_i)_{i=1}^k$, $\mathcal{I}' = b' \ \iddots \ c'$ and $\mathcal{A}'$ consists of $\mathcal{X}' = (x'_i)_{i=1}^{\ell'}$, $\mathcal{Y}'=(y'_i)_{i=1}^{\ell'}$ are a shift down by $1$ from their counterparts (except that the initial $m$ of $\mathcal{D}$ is shifted down by $2$ to become $m-2$ in $\mathcal{D}'$, and $\mathcal{A}'$ loses the last two elements $m-1 \ 1$ of $\mathcal{A}'$ completely). If $b \neq c$ and $\ell \geq 2$ in the original, then now $b' \neq c'$ but $x'_1 = c' +1$, so by the inductive hypothesis, $\pi' \in \mathcal{T}_{k-1}(132)$ and so by the second part of \Cref{lemma:paradigm5}, $\pi \in \mathcal{T}_m(132)$. If $b \neq c$ and $\ell = 1$ (recall we saw that if $\pi$ takes the form $(m \ \dots \ m-1 \ 1)$ then $\ell \geq 1$), then since $x_1 = c + 1$, $c = m-2$; since $a_s > c$, $k=1$ and so $\pi = (m \ 2 \ \iddots \ m-1 \ 1) = \beta_m \in \mathcal{T}_m(132)$. If $b = c$, then now $b' = c'$ and so since the three numbered conditions of \Cref{thm:paradigm} are still satisfied after the shift, and the extra stipulation is irrelevant, again $\pi' \in \mathcal{T}_{d-1}(132) \implies \pi \in \mathcal{T}_m(132)$ by appealing to the second part of \Cref{lemma:paradigm5}.

	\end{proof}

	The repeated application of this theorem will resolve most of the cases in the discussion that follows. 
	
	\section{The case $k=2$} \label{sec:keq2}
	\subsection{Preliminaries, and cycles of type $(n \ \dots \ n-1 \ 1)$} \label{subsec:rightcase}
	We first mimic the proof of \Cref{thm:kgeq3} to reduce to the case where $\pi$ is cyclic, assuming $n \geq 4$. If $\pi(n) = n$, then just as in the proof of \Cref{thm:kgeq3}, we find $t_{n-1}^2(132)$ permutations, while if $\pi$ contains the cycle $(n \ 1)$, then similarly $\pi \notin \mathcal{T}_n^2(132)$ at all unless $\pi = \theta^{-1}(\alpha_n)$. It follows that if we define $\mathcal{F}_n$ to be the set of cyclic permutations in $\mathcal{T}_n^2(132)$, and label its cardinality by $f(n)$, then $t_n^2(132) = t_{n-1}^2(132) + f(n) + 1$. We hence focus now on enumerating $\mathcal{F}_n$. 
	
	\begin{lemma}\label{lemma:keq2right}
		For $n \geq 5$, the number of permutations in $\mathcal{F}_n$ of type $(n \ \dots \ n-1 \ 1)$ is equal to $f(n-3) + 1$. 
	\end{lemma}
	
	\begin{proof}
		From \Cref{lemma:paradigm5} we know that if a permutation $\pi$ of type $(n \ \dots \ n-1 \ 1)$ is in $\mathcal{T}_n(132)$ then upon deleting $n-1$ and $1$ and shifting elements down by $1$ (and $n \to n-2$) we get a cyclic permutation $\pi' \in \mathcal{T}_{n-2}(132)$. By \Cref{lemma:paradigm2}, unless the resulting permutation is $\alpha_{n-2}$, we either end up with a permutation of type $(n-2 \ n-3 \ \dots \ 1)$ or $(n-2 \ \dots \ n-3 \ 1)$. (Note that if the resulting permutation is $\alpha_{n-2}$, then the original permutation was actually $\beta_n$, which we know is in $\mathcal{T}_n(132)$ by \Cref{lemma:alphabetacalc}). 
		
		Observe that in both cases, $\theta(\pi)$ fixes $n-1$ and swaps $n$ and $1$, so $\theta^2(\pi)$ ends with $n-1 \ n \ 1$. These terms can be ignored when considering if $\theta^2(\pi)$ avoids $132$, since none of them can participate in a $132$-pattern. Therefore, it remains to determine whether the sub-permutation of $\{2, 3, \dots, n-2\}$ in $\theta(\pi)$ is $132$-avoiding as a substring of $\theta^2(\pi)$. 
		
		If $\pi'$ is of type $(n-2 \ n-3 \ \dots \ 1)$, then note that by applying \Cref{lemma:paradigm4} to $\pi'$, we obtain a permutation $\pi'' = (n-3 \ \dots \ 1) \in \mathcal{T}_{n-3}(132)$; however, this is the sub-permutation of $\{2, 3, \dots, n-2\}$ found in $\theta(\pi)$, and so when we pass to $\theta^2(\pi)$, it will be $132$-avoiding if and only if $\pi'' \in \mathcal{T}_{n-3}^2(132)$, i.e. $\pi'' \in \mathcal{F}_{n-3}$. Thus by the second part of \Cref{lemma:paradigm4}, since $\pi''$ can be any element of $\mathcal{T}_{n-3}(132)$ that is not $\alpha_{n-3}$, there are $f(n-3)-1$ such permutations $\pi''$ and so $f(n-3)-1$ possible $\pi$ from this case. 
		
		If the resulting permutation is of type $(n-2 \ \dots \ n-3 \ 1)$, we claim that there is only one valid permutation. This is because the original permutation takes the form $(n \ \dots n-2 \ 2 \ n-1 \ 1)$ (as seen by undoing the transformation stipulated in \Cref{lemma:paradigm5}), which means that $\theta(\pi)$ contains the cycles $(n \ 1)$, $(n-1)$ and $(n-2 \ 2 \ \dots \ n-3)$. $\theta(\pi)$ cannot have any more cycles, or if $x$ lies in a different cycle, we see a $132$-pattern $x \dots n-2 \dots n-3$ form (as the cycle containing $x$ comes before the cycle containing $n-2$ and $n-3$, and $2 < x < n-3$.) So the cycle $(n-2 \ 2 \ \dots \ n-3)$ must in fact be the remaining $n-2$ elements. 
        
        But this forces the elements between $2$ and $n-3$ to be increasing, or a $132$ pattern $2 \dots x \dots y$ will form with a decreasing pair $x > y$ after $2$ in $\theta^2(\pi)$. This means we have $(n-2 \ 2 \ 3 \ \iddots \ n-3)$ (so that $\theta^2(\pi)$ is now definitely $132$-avoiding). Now $\theta(\pi) = n \ 3 \ 4 \ \dots \ n-2 \ 2 \ n-1 \ 1$, which (upon passing back to $\pi = (n \ 3 \ 4 \ \iddots \ n-2 \ 2 \ n-1 \ 1)$) we can view as $\beta_{n-2}$ plus an $(x_\ell, y_\ell)$ pair (i.e. the pre-image of $\beta_{n-2}$ in the transformation of \Cref{lemma:paradigm5}), so indeed this $\pi \in \mathcal{F}_n$. 

        In total, we have $1 + (f(n-3) - 1) + 1 = f(n-3)+1$ such permutations, as required. 
	\end{proof}
	
	We already know from \Cref{lemma:alphabetacalc} that for $n \geq 5$, $\alpha \in \mathcal{T}_n^2(132)$. Therefore, by \Cref{lemma:paradigm2}, it suffices to enumerate the elements of $\mathcal{F}_n$ with standard cycle form of type $(n \ n-1 \ \dots \ 1)$. 
	
	\subsection{The key quantity $m$, and cases $m \neq 2$} \label{subsec:statisticm}
	
	We define a key concept which will be useful later. Given a cyclic permutation in standard cycle form, we will use the quantity $m(\pi)$ (although we will typically omit the argument) to denote the largest integer such that for all $0 \leq i \leq m(\pi)$, $\theta(\pi)(i+1) = n-i$. In particular, for cycle forms of type $(n \ \dots \ n-1 \ 1)$, and for $\alpha$, this quantity is zero, whereas it can take any value from $1$ to $n-4$, as well as $n-1$, in the cycle forms of type $(n \ n-1 \ \dots \ 1)$. (Note that if $m \geq n-3$, then we know $\pi = (n \ n-1 \ \ddots \ 3 \dots)$ at least: now $(n \ n-1 \ \ddots \ 3 \ 1 \ 2)$ does not satisfy the conditions of \Cref{thm:paradigm} (since $\mathcal{A}$ is forced to be empty, so $\mathcal{I} = 1 \ 2$, so $b \neq c$ but $\ell=0$, contradiction), so the only option is $\pi = (n \ \ddots \ 1)$ with $m=n-1$. So $m \notin \{n-2, n-3\}$.)
	
	\begin{lemma}\label{lemma:exactm}
		If $m \geq 1$, and $m \neq n-1$ (i.e. $\pi \neq \theta(\alpha_n)$), then in $\pi$, $n-m-1 \mapsto 1$ (i.e. the cycle is of type $(n \ n-1 \ \ddots \ n-m \ \dots \ n-m-1 \ 1)$.)
	\end{lemma}	
	
	\begin{proof}
		Since $m \geq 1$, the cycle form is of type $(n \ n-1 \ \dots \ 1)$ and so ends in $1$; hence after removing the $m$ largest elements at the start (by applying \Cref{lemma:paradigm4} $m$ times), the resulting cycle type is \emph{not} $(n-m \ n-m-1 \ \dots 1)$ (by definition of $m$, and since $\pi \neq \theta(\alpha_n)$, so that there are elements that do not lie in the initial arithmetic progression of common difference $-1$.) As a result, it must have a cycle form of type $(n-m \ \dots \ n-m-1 \ 1)$, because it can't be $\alpha_{n-m}$ (since it ends in $1$), which gives that $n-m-1$ is at the end (i.e. $n-m-1 \mapsto 1$).
	\end{proof}
	
	\begin{lemma}\label{lemma:meq1}
		Let $n \geq 5$. Exactly one element of $\mathcal{F}_n$ has $m = 1$. 
	\end{lemma}
	
	\begin{proof}
		Consider $\pi = (n \ n-1 \ \dots \ a \ n-2 \ 1)$ for some number $a$. After applying the transformations stipulated in \Cref{lemma:paradigm4} and then in \Cref{lemma:paradigm5} to delete first the $n$ and then remove the $n-2$ and $1$, we find that unless the result is $\alpha_{n-3}$ (and $a = n-3$), then $a = 2$. For $n=5$, these result in the same thing $(2 \ 1)$, with $\pi = (5 \ 4 \ 2 \ 3 \ 1)$ the one permutation in question. So consider $n \geq 6$ now. 
		
		Suppose first that $a=2$. Now we see the cycle $(n-1 \ n-2 \ 2)$ in $\theta(\pi)$, the first two elements of which form a $132$-pattern $x \dots n-1 \dots n-2$ (in $\theta^2(\pi)$) with any term $x$ which comes prior to this (and if $n \geq 6$ then there are indeed terms before this), so such permutations do not work. 
		
		If instead $a=n-3$ and the result was $\alpha_{n-3}$, we now have the permutation $\pi = (n \ n-1 \ 2 \ 3 \ \iddots \ n-2 \ 1)$. (This satisfies \Cref{thm:paradigm} with $\mathcal{D} = n \ n-1$, $\mathcal{I} = 2 \ \dots \ n-3$, and $\mathcal{A} = n-2 \ 1$, so $\pi \in \mathcal{T}_n(132)$.) In this case, we find the standard cycle form of $\theta(\pi)$ as $(n-1 \ n-2 \ n-3 \ \ddots \ 2)(n \ 1)$, which means that $\theta^2(\pi)$ is also $132$-avoiding, giving us our one permutation with $m=1$. 
	\end{proof}
	
	\begin{lemma}\label{lemma:mbignbig}
		There is at most one permutation in $\mathcal{F}_n$ for which $m \geq 3$ and $n > 2m+2$, and such a permutation exists precisely for $n=2m+3$ (in particular, $n$ must be odd and at least $9$.) 
	\end{lemma}
	
	\begin{proof}
		We know that $\theta(\pi)$ contains the cycle $(n \ 1)$. Furthermore, by the definition of $m$, for $1 \leq b \leq m$, $\theta(\pi)(b+1)=n-b$. We also know that $n-1 \mapsto n-m-1$ (by \Cref{lemma:exactm}). Therefore, the cycle notation of $\theta(\pi)$ ends with $(n-1 \ n-m-1 \ \dots)(n \ 1)$. 

		Any element $2 \leq a < n-m-1$ necessarily appears in the ellipted part above, since if it appears beforehand then $a \ n-1 \ n-m-1$ is a $132$-pattern in $\theta^2(\pi)$. However, since $n > 2m+2$, $n-m-1 > m+1$, so for $1 \leq b \leq m$, $2 \leq b+1 < n-m-1$, which means that $b+1$ appears in said ellipted part above. 
		
		However, $b+1 \mapsto n-b$ for these $b$ (as noted), which means that for $2 \leq b \leq m$, $n-b$ also appears in the ellipted part in the cycle above (for $b=1$, $2 \mapsto n-1$ is encapsulated in the cycle wrapping back around). In total, we first showed that all numbers $\{2, 3, \dots, n-m-2\}$ are in this cycle, and then we showed that all numbers $\{n-m, n-m+1, \dots, n-2\}$ are in this cycle as well, which means that the cycle contains all elements other than $n$ and $1$. 
		
		Now, because the cycle has $n-m-1$ second, and afterwards appear $m-1$ pairs $b+1 \mapsto n-b$ for $2 \leq b \leq m$ (and a lone $2$, whose $n-1$ is back at the start, and necessarily resides at the end of the cycle), with $n-b > n-m-1$, these $m-1$ pairs must appear in decreasing order of $b$, or else $n-m-1$, $n-b'$, $n-b''$ form a $132$-pattern when $b' < b''$. Furthermore, the remaining (unpaired) elements are in the range $[m+2, n-m-2]$ and so cannot appear after the pair $m+1 \mapsto n-m$ ($b=m$), which means they must appear before this. As a result, the $m-1$ pairs $b+1 \mapsto n-b$ are actually consecutive, which means that for $2 \leq b \leq m$, we also have $n-b \mapsto b$. 
		
		Now the one-line notation of $\theta(\pi)$ (and thus cycle notation of $\pi$) is \[n \ n-1 \ \dots \ n-m \ [m+1, n-m-2] \ m \ m-1 \ \dots \ 2 \ n-m-1 \ 1\] (where we denote by $[m+1, n-m-2]$ the elements of $\{m+1, \dots, n-m-2\}$ in some order), to which we can apply \Cref{thm:paradigm} (in order to check whether $\pi$ is $132$-avoiding). Because $m \geq 3$, there is clearly only one pair $(x_1, y_1)$ in $\mathcal{A}$ (since before $(n-m-1, 1)$ we have $(3, 2)$, and all $x_i$ exceed $b$ and all $y_i$ are less than $b$, leading to no possible candidates for $b$). As a result, the remaining part of the cycle notation of $\pi$ must be decreasing ($\mathcal{D}$) and then increasing ($\mathcal{I}$); the increasing suffix can only be $\{2\}$, which forces the rest of $\pi$ to be decreasing, yielding $\pi = (n \ n-1 \ \ddots \ n-m \ n-m-2 \ \ddots \ 2 \ n-m-1 \ 1)$. 

		Assume that $n > 2m+3$. Then $m+1 \neq n-m-2$. We can read off from the one-line notation of $\theta(\pi)$ that $n-m-1 \mapsto m+1$, and we already know that $m+1 \mapsto n-m \mapsto m \mapsto n-m+1 \mapsto \dots \mapsto 3 \mapsto n-2 \mapsto 2 \mapsto n-1 \mapsto n-m-1$. But  we require $n-m-2$ to be in this cycle and it isn't, so this permutation does not work either if $n > 2m+3$. 
		
		On the other hand, if $n=2m+3$ then this cycle does contain everything, and so we just get $\theta^2(\pi) = n-m-1 \ m+1 \ n-m \ m \ \dots \ 2 \ n-1 \ n \ 1$, which is clearly $132$-avoiding; we can see by \Cref{thm:paradigm} that $\pi$ and $\theta(\pi)$ are $132$-avoiding too ($\mathcal{D} = n \ n-1 \ \ddots \ n-m \ n-m-2 \ \ddots \ 3$, $\mathcal{I}=2$, $\mathcal{A} = n-m-1 \ 1$). Thus this sole permutation must satisfy $n=2m+3$. 
	\end{proof}
	
	\begin{lemma}\label{lemma:mbignsmall}
		There is either one or two permutations counted by $f(n)$ for which $m \geq 3$ and $n \leq 2m+2$: $(n \ n-1 \ \dots \ 2 \ 1)$ always, and a second with $n=2m+2$ (i.e. it exists precisely when $n$ is even and at least $8$.) 
	\end{lemma} 	
	
	\begin{proof}
		Entirely analogously to the proof of \Cref{lemma:mbignbig}, we know that in $\theta(\pi)$, we have the cycle $(n \ 1)$, $n-1 \mapsto n-m-1$, and for $1 \leq b \leq m$, $b+1 \mapsto n-b$. Assume for now that $m+4 < n < 2m+2$ (we will handle the other cases at the end). Then $3 < n-m-1$, which means that $3$ must appear in the cycle $(n-1 \ n-m-1 \ \dots)$ rather than in a cycle before it (or $\theta^2(\pi)$ contains a $132$-pattern); but $3 \mapsto n-2$, and so $n-2$ appears in this cycle too. But this will lead to $132$-patterns: 
		
		\begin{enumerate}
			\item If $n = 2r + 1$ is odd, then we know $r \leq m$. So by taking $b = r$, we find that $r+1 \mapsto n-r = r+1$. So $r+1$, as a fixed point of $\theta(\pi)$, appears by itself before the $(n-1 \ n-m-1 \ \dots \ n-2 \ \dots)$ cycle in the cycle form of $\theta(\pi)$, forming a $132$-pattern $r+1 \ n-1 \ n-2$ in $\theta^2(\pi)$. (Since $m \geq 3$, and $n > m+4$, $r \geq 4$, so $r+1 < n-2 = 2r-1$.) 
			\item If $n=2r$ is even, then $r \leq m$ (because we're assuming $n < 2m+2$ for now). Taking $b=r-1$ and $b=r$, we find $r \mapsto r+1$ and $r+1 \mapsto r$. So $(r+1 \ r)$, as a $2$-cycle in $\theta(\pi)$, appears before the $(n-1 \ n-m-1 \ \dots \ n-2 \ \dots)$ cycle in the cycle form of $\theta(\pi)$, forming a $132$-pattern $r+1 \ n-1 \ n-2$ in $\theta^2(\pi)$. (Again, since $r \geq 4$, $r+1 < n-2=2r-2$.) 
		\end{enumerate}

        Now we handle the specific boundary cases excluded above. 
        
		If $n \leq m+3$, then the cycle form of $\pi$ is already determined at $m+2$ out of a possible $n \leq m+3$ points (the first $m+1$ points, and the last point which is $1$), which is enough to deduce that $\pi$ is the first permutation in the statement of the claim. If $n=m+4$, it is either that or $(n \ n-1 \ \dots \ 4 \ 2 \ 3 \ 1)$. But if $\pi$ is this latter permutation, then $\theta(\pi)$ contains the cycle $(n-1 \ 3 \ n-2 \ 2)$, so if $n \geq 7$ (which holds, because $n=m+4$ and $m \geq 3$), then $4$ appears prior to $n-1 \ 3 \ n-2 \ 2 \ n \ 1$ in $\theta^2(\pi)$, being none of these numbers, hence forming a $132$ pattern with $n-1$ and $n-2$. 
		
		If $n=2m+2$, then $\pi = (2m+2 \ 2m+1 \ \ddots \ m+2 \ \dots \ m+1 \ 1)$, by \Cref{lemma:exactm}. By applying \Cref{lemma:paradigm4} $m$ times, we get that $(m+2 \ \dots \ m+1 \ 1) \in \mathcal{T}_{m+2}(132)$. Now (as in the proof of \Cref{lemma:meq1}), apply \Cref{lemma:paradigm5} to find that either the $2$ is immediately before the $m+1$ (i.e. $\pi = (2m+2 \ \ddots \ m+2 \ \dots \ 2 \ m+1 \ 1)$), or the result is $\alpha_m$, so that $\pi = (2m+2 \ \ddots \ m+2 \ 2 \ \iddots \ m+1 \ 1)$. 
		
		In the latter case, we find $(2m+1 \ m+1 \ m+2 \ 2)$ in $\theta(\pi)$, so $3$ appears before $2m+1 \ m+1 \ m+2 \ 2 \ 2m+2 \ 1$ in $\theta^2(\pi)$, forming a $132$-pattern $3 \ 2m+1 \ m+1$ (since $3 \leq m$ is less than both of these). Otherwise, we are in the former case, and so we have $2m \mapsto 2$ in $\theta(\pi)$, and $2 \mapsto 2m+1$, which means that $\theta(\pi)$ in cycle form ends $(2m+1 \ m+1 \ \dots \ 2m \ 2)(2m+2 \ 1)$. In order to avoid a $132$-pattern with $2m+1$ and $2m$, all other numbers must lie in the ellipted part, which involves the remaining pairs $b+1 \mapsto n-b$ for $2 \leq b \leq m$. Just as in \Cref{lemma:mbignbig}, these pairs must appear in decreasing order of $b$ or else $m+1$, $n-b'$, $n-b''$ form a $132$-pattern when $b' < b'' \leq m$.

		Therefore $\theta(\pi)$ in cycle form is \[(2m+1 \ m+1 \ m+2 \ m \ \dots \ 2m-1 \ 3 \ 2m \ 2)(2m+2 \ 1)\] (where, starting from the 2nd and 3rd elements of the first cycle and reading alternately, we get the arithmetic sequences $m+1 \ \ddots \ 2$ and $m+2 \ \iddots \ 2m$), from which we can see that $\theta^2(\pi)$ is $132$-avoiding. Also, the one-line of $\theta(\pi)$ is \[2m+2 \ 2m+1 \ 2m \ 2m-1 \ \dots \ m+2 \ m \ m-1 \ \dots \ 3 \ 2 \ m+1 \ 1\] to which we can apply \Cref{thm:paradigm}: take $\mathcal{I}=2$, $\mathcal{A} = m+1 \ 1$ and $\mathcal{D}$ to be the entire prefix. So $\pi$ and $\theta(\pi)$ are also $132$-avoiding. This gives us our (potential) second permutation. 
	\end{proof}
	
	Let us take stock of what has been proven when $n \geq 7$. $\alpha_n$ is counted by $f(n)$ due to \Cref{lemma:alphabetacalc}. We also have $f(n-3)+1$ permutations of cycle type $(n \ \dots \ n-1 \ 1)$ by \Cref{lemma:keq2right}, which together with $\alpha_n$ make up the permutations with $m=0$. We also have one permutation with $m=1$ (by \Cref{lemma:meq1}), one permutation with $m=n-1$ (namely $(n \ n-1 \ \dots \ 2 \ 1)$ from \Cref{lemma:mbignsmall} --- which works even when $m \geq 3$ is false as it is $\theta(\alpha_n)$), and one permutation with $m = \left\lfloor \frac{n-2}2\right\rfloor$, arising from either \Cref{lemma:mbignbig} or \Cref{lemma:mbignsmall} depending on the parity of $n$. 
	
	For $n \leq 5$ we can manually verify that every cyclic permutation in $\mathcal{T}_n(132)$ is also in $\mathcal{T}_n^2(132)$. Therefore, for these $n$, $f(n)$ will equal $F_n$, the $n$th Fibonacci number. 

    When $n=1$, the only permutation on $[n]$ is $\pi = 1$, which has $\theta^2(\pi)=\theta(\pi)=\pi$, and $\pi$ is $132$-avoiding. Thus $\mathcal{T}_1(132)=\mathcal{T}_1^2(132)$. 

    When $n=2$, the only cyclic permutation on $[n]$ is $\pi = (2 \ 1) = 2 \ 1$, which has $\theta^2(\pi)=\theta(\pi)=\pi$, and $\pi$ is $132$-avoiding. Thus $\mathcal{T}_2(132)=\mathcal{T}_2^2(132)$. 

    When $n=3$, the only cyclic permutations on $[n]$ are $\pi_1 = (3 \ 1 \ 2) = 2 \ 3 \ 1$ and $\pi_2 = (3 \ 2 \ 1) = 3 \ 1 \ 2$. Now $\theta(\pi_1)=\pi_2$, so $\theta^2(\pi_1)=\theta(\pi_2)$; $\theta(\pi_2)= 3 \ 2 \ 1 = (2)(3 \ 1)$, so we can see that $\theta^j(\pi_i)$ is $132$-avoiding for $1 \leq i \leq 2$, $0 \leq j \leq 2$ and so $\mathcal{T}_3(132)=\mathcal{T}_3^2(132)$. 

    When $n=4$, there are six cyclic permutations on $[n]$: $\pi_3 = (4 \ 1 \ 2 \ 3) = 2 \ 3 \ 4 \ 1$, $\pi_4 = (4 \ 1 \ 3 \ 2) = 3 \ 4 \ 2 \ 1$, $\pi_5 = (4 \ 2 \ 1 \ 3) = 3 \ 1 \ 4 \ 2$, $\pi_6 = (4 \ 2 \ 3 \ 1) = 4 \ 3 \ 1 \ 2$, $\pi_7 = (4 \ 3 \ 1 \ 2)=2\ 4 \ 1 \ 3$, $\pi_8 = (4 \ 3 \ 2 \ 1)=4 \ 1 \ 2 \ 3$. We can see that only $\pi_3$, $\pi_6$ and $\pi_8$ are in $\mathcal{T}_4(132)$ (which matches the count of $F_4=3$), and that $\theta^2(\pi_3)= 4 \ 3 \ 2 \ 1$, $\theta^2(\pi_6)= 2 \ 3 \ 4 \ 1$ and $\theta^2(\pi_8)= 3 \ 2 \ 4 \ 1$, so that all three are furthermore in $\mathcal{T}_4^2(132)$. 

    When $n=5$, we will apply \Cref{lemma:paradigm4} and \Cref{lemma:paradigm5} to reduce the amount of work. By \Cref{lemma:paradigm2}, if $\pi \in \mathcal{T}_5(132)$, there are three cases:
    \begin{enumerate}
        \item We could have $\pi=\alpha_5$.
        \item We could have $\pi(1)=n$ and $\pi(n)=n-1$. Then by \Cref{lemma:paradigm4}, there is a bijective correspondence between the set of these $\pi$ and the set $\mathcal{T}_4(132)\backslash\{\alpha_4\}=\{\pi_3, \pi_6\}$ obtained by deleting the $5$ at the start of the cycle form. This corresponds to $\pi_9=(5 \ 4 \ 2 \ 3 \ 1)$ and $\pi_{10}=(5 \ 4 \ 3 \ 2 \ 1)$. 
        \item We could have $\pi(1)=n$ and $\pi(n-1)=1$. Then by \Cref{lemma:paradigm5} there is a bijective correspondence between the set of these $\pi$ and the set $\mathcal{T}_3(132) = \{\pi_1, \pi_2\}$ obtained by deleting the $4$ and $1$ at the end of the cycle form and shifting terms down in an order-preserving manner; this corresponds to $\pi_{11}=(5 \ 2 \ 3 \ 4 \ 1)$ and $\pi_{12}=(5 \ 3 \ 2 \ 4 \ 1)$. 
    \end{enumerate}

    So these are our $5=F_5$ elements of $\mathcal{T}_5(132)$; we need check they are all elements of $\mathcal{T}_5^2(132)$. By \Cref{lemma:alphabetacalc}, $\alpha_5 \in \mathcal{T}_5^2(132)$. Now $\theta(\pi_9)=(4 \ 3 \ 2)(5 \ 1)$, $\theta(\pi_{10})=(3) (4 \ 2)(5 \ 1)$, $\theta(\pi_{11})=(2)(3)(4)(5 \ 1)$ and $\theta(\pi_{12})=(3 \ 2)(4)(5 \ 1)$ from which it is obvious that $\pi_9$, $\pi_{10}$, $\pi_{11}$, $\pi_{12}$ are all contained in $\mathcal{T}_5^2(132)$. Hence $\mathcal{T}_5(132)=\mathcal{T}_5^2(132)$. 
	
	For $n \in \{6, 7\}$, we see that the construction for $m = \left\lfloor \frac{n-2}2 \right\rfloor$ works when taken with $m=2$, being $631245 \stackrel{\theta}{\to} 654231 \stackrel{\theta}{\to} 534261$ for $n=6$ and $7421356 \stackrel{\theta}{\to} 7653241 \stackrel{\theta}{\to} 6435271$ for $n=7$. For $n=6$ we can see that the above is in fact the only possible permutation with $m=2$ (since $m=2$ implies a cycle form of the type $(6 \ 5 \ 4 \ \dots \ 3 \ 1)$), while for $n=7$, there is one other possibility, $\pi=(7 \ 6 \ 5 \ 2 \ 3 \ 4 \ 1)$; however, here $\theta^2(\pi) = 5\underline{364}271$ which has a $132$-pattern. Thus we can see that the $f(n-3)+5$ permutations stated above are in fact all the elements of $\mathcal{F}_6$, $\mathcal{F}_7$ respectively, giving $f(6)=7$ and $f(7)=8$ as well. 
	
	For $n \geq 8$, \Crefrange{lemma:keq2right}{lemma:mbignsmall} taken together cover all values of $m \neq 2$, and because $\left\lfloor \frac{n-2}2 \right\rfloor \geq 3$, none of them have $m = 2$. Thus it remains to determine how many permutations in $\mathcal{F}_n$ have $m=2$. We call this set of permutations $\mathcal{G}_n$ and its cardinality $g(n)$. 
	
	\subsection{The paradigm revisited} \label{subsec:newparadigm}
	
	We now have the case of cycles of type $(n \ n-1 \ n-2 \ \dots \ n-3 \ 1)$ (since $m=2$, and \Cref{lemma:exactm} applies). Looking at $\theta(\pi)$, we find $(n \ 1)$ and $(n-1 \ n-3 \ \dots \ 2)$. Because $n - 3 > 3$, we cannot have $3$ appear in a cycle preceding this latter cycle, or else $3 \ n-1 \ n-3$ is a $132$-pattern. But we know that $3 \mapsto n-2$, so $n-2$ appears in this second cycle. Then in order to avoid a $132$-pattern with $n-1$ and $n-2$, all other elements $4 \leq a \leq n-4$ must appear in the second cycle too. Furthermore, they all appear left of $3 \mapsto n-2$ (or else would be involved in a $132$-pattern $3 \ n-2 \ a$ with those two elements), so we know that $3 \mapsto n-2 \mapsto 2$ is the end of the cycle. 
	
	As a result, we see that upon discarding $(n \ 1)$ from $\theta(\pi)$, we are left with a cyclic permutation of the set $\{2, 3, \dots, n-1\}$, of the form $(n-1 \ n-3 \ \dots \ 3 \ n-2 \ 2)$, which is $132$-avoiding when re-interpreted as part of the one-line notation of $\theta^2(\pi)$; let us denote this permutation of $\{2, 3, \dots, n-1\}$ by $\tau$. In the cyclic notation of $\theta(\pi)$, this sub-permutation is $132$-avoiding too. It follows that $\tau$ belongs to $\mathcal{T}_{n-2}(132)$, in the sense that if we subtract $1$ from each element of $\tau$ we get a permutation of $\{1, 2, \dots, n-2\}$ that is in $\mathcal{T}_{n-2}(132)$.  This means we seek cycles matching $(n \ n-1 \ n-2 \ \dots \ n-3 \ 1)$ (in line with \Cref{thm:paradigm}), such that if we drop the brackets, $n$, and $1$, we have the one-line form of a cyclic permutation $\tau \in \mathcal{T}_{n-2}(132)$ on $\{2, 3, \dots, n-1\}$. 
    
    So we need a one-line version of \Cref{thm:paradigm}. 
	
	This brings us to the following:
	
	\begin{corollary}\label{corr:paradigm}
        Let $\pi \neq \alpha_n$ be a cyclic permutation in $\mathcal{T}_n(132)$, and assume the notation of \Cref{thm:paradigm}. 

        If $\ell=0$, then $\pi = n \ 1 \ 2 \ \iddots \ n-1$. \\

        If $\ell \geq 1$, then $\pi$ appears in one-line notation as follows:

        \begin{enumerate}
			\item First appears $a_1 = n$; 
			\item then all $x_i$ in decreasing order of size \emph{except} $x_1$;
			\item then all elements of $b$, $b+1$, $\dots$, $c$ \emph{except} $b$;
			\item then $x_1$;
			\item then some number of $y_i$ (in decreasing order of size);
			\item then $b$;
			\item and finally some number of $y_i$ and $a_j$ ($y_i$ in decreasing order of size, $a_j$ in increasing order of size), ending in $a_2$. 
		\end{enumerate}

    \end{corollary}
    
	
	\begin{proof}
        Suppose that $\pi \in \mathcal{T}_n(132)$ is cyclic and can be written as $(\mathcal{D} \ \mathcal{I} \ \mathcal{A})$ with the sequences as notated in \Cref{thm:paradigm}. 

        Then if $\ell = 0$, we know that $b = c < a_s < \dots < a_1$ are the elements $\{1, 2, \dots, n\}$, and so $\pi = (n \ n-1 \ \dots \ 1)$ with $k=n-1$ and $b=1$; thus $\pi = n \ 1 \ 2 \ \dots \ n-1$ adheres to the conditions (first appears $a_1=n$, then steps 2, 3, 4 and 5 are skipped, then $1$ appears, then the $a_i$ appear in increasing order of size until $a_2=n-1$.) Otherwise, assume $\ell \geq 1$.

        Now we know that $y_\ell < \dots < y_1 < b \leq \dots \leq c$, and then larger than $c$ are $a_s < \dots < a_1$ and $x_1 < \dots < x_\ell$, with $x_1 = c + 1$ if $b \neq c$. Thus the numbers $1$, $2$, $\dots$, $\ell + (c-b) + 1$ are the $y_i$ in reverse order followed by $b$, $\dots$, $c$. By reading off $(\mathcal{D} \ \mathcal{I} \ \mathcal{A})$, $y_\ell \mapsto a_1$ and $y_i \mapsto x_{i+1}$ for $i < \ell$, so that the first $\ell$ elements of $\pi$ in one-line form are steps 1 and 2, and following this is steps 3 and 4 (since $\ell \geq 1$ means $x_1$ exists and $\pi(c)=x_1$). 

        What remains now are the images of the $x_i$ and the $a_i$ other than $a_1$. The image of $a_s$ is $b$; therefore, if there are $m$ values $x_1 < \dots < x_m$ between $c$ and $a_s$, then we see the first $m$ $y_i$ before seeing $b$. Afterwards we can see any mix of $y_i$ and $a_j$. The last element seen is the image of $a_1=n$; if $s=1$, then step 7 should be constituted as listing no values of $a_i$, while if $s > 1$ then the final element is $a_2$. It follows that if $\pi \in \mathcal{T}_n(132)$ is cyclic, it is possible to apportion its one-line form according to the seven steps such that the resulting choices of $\mathcal{D}$, $\mathcal{I}$, $\mathcal{A}$ adhere to the stipulations of \Cref{thm:paradigm}.

		
		
		
		
	\end{proof}
	\subsection{Applications of the new paradigm} \label{subsec:finish}
    
	Let us first glean some basic facts about $\tau$. Note that everything is shifted up by $1$ from a permutation in $\mathcal{T}_{n-2}(132)$; let us denote $\tau = (\mathcal{D} \ \mathcal{I} \ \mathcal{A})$ in the notation of \Cref{thm:paradigm}, except increased by $1$ (so that e.g. $a_1=n-1$). 
    
    Since after $a_1 = n-1$ we see $n-2$, which cannot be $b$ (because if it were then by \Cref{corr:paradigm} we cannot have $\ell \geq 1$, and so $\ell=0$, but $\tau \neq (n-1 \ 2 \ \iddots \ n-2)$), this means that $x_\ell = n-2$, while at the end we see $n-3$, and so $a_2 = n-3$. (In particular, $s \geq 2$ and $\ell \geq 1$). We now make the more restrictive determinations on the structure. 
	
	\begin{lemma}\label{lemma:beqc}
		It must be the case that $b = c$ in $\tau = (\mathcal{D} \ \mathcal{I} \ \mathcal{A})$.
	\end{lemma}
	
	\begin{proof}
		Assume otherwise. Then we know that in $\tau$, $x_1=c+1$. So we know that in the one-line form of $\tau$, after $x_1$ appears $y_1$. Denote $\pi = (\mathcal{D}' \ \mathcal{I}' \ \mathcal{A}')$ (where we will have $\mathcal{D}' = (a_j')_{j=1}^{s'}$, $\mathcal{I'} = b' \ \iddots \ c'$ and $\mathcal{A}'$ to be the interleaving of $(x_i')_{i=1}^{\ell'}$ and $(y_i')_{i=1}^{\ell'}$).

        Therefore in the one-line form of $\tau$, as per \Cref{corr:paradigm}, we first see a decreasing run consisting of $a_1$ followed by all $x_i$ except $x_1$ and then $b$; it then increases until $c-1$, then we see $x_1$, and then $y_1$. (Since $x_1 > c-1$, even if $b=c-1$, we still have a decreasing run, followed by at least one increase, followed by a decrease, and this second decrease is initiated by $y_1$ following $x_1$.) This is embedded within $\pi=(\mathcal{D}' \ \mathcal{I}' \ \mathcal{A}')$; the initial $n$ simply lengthens the first increasing sequence by $1$, and the final $1$ does not impact this initial decrease-increase-decrease. 
        
        In $\pi$, we can see that as $\pi \neq (n \ n-1 \ \dots \ 1)$, $\ell' \geq 1$ (indeed, $x'_{\ell'} = n-3$, $y'_1=1$). More importantly, this means that we can match up the decrease-increase-decrease: the decreasing sequence is $(a'_j)_{j=1}^{k'}$ followed by $b'$; thus the increasing sequence is $b'$ through to $c'-1$ and then $x_1'$ (again, we see that even if $b'=c'-1$, the increasing part exists due to $x'_1 > c'-1$), and then the second decrease begins with $y'_1$ following $x'_1$. Hence we know that $x'_1=x_1$ and $y'_1=y_1$. 

        But in keeping with \Cref{corr:paradigm}, after seeing $y_1$, we must either see $y_2$ or $b$. But both of these are smaller than $x_1=x_1'$, so neither is a valid candidate for $x_2'$. This is a contradiction. 
	\end{proof}
	
	\begin{lemma}\label{lemma:ya_alt}
		Once we have seen both $y_i$'s and $a_j$'s in the one line form of $\tau$ (in step 7 in the notation of \Cref{corr:paradigm}), they must alternate (and end on $a_2$). 
	\end{lemma}	
	\begin{proof}
		Because $b = c$ in the cyclic form $\tau = (n-1 \ n-3 \ \dots \ 3 \ n-2 \ 2)$ (\Cref{lemma:beqc}), when reading the one-line form of $\tau$ under the one-line paradigm, ``all elements of $b$, $b+1$, $\dots$, $c$ except $b$'' (step 3 of \Cref{corr:paradigm}) is an empty set, so after $a_1=n-1$ we actually see all $x_i$ in decreasing order. Then there are two possibilities, based on whether step 5 of \Cref{corr:paradigm} is empty or not:
		\begin{itemize}
			\item (Pattern 1) We see at least one $y_i$ before $b$ (i.e. step 5 is non-empty). This means that $\pi$'s one-line notation begins with \[a_1 \ x_\ell \ \dots \ x_1 \ y_1 \ \dots \ y_t \ b\] for some $t \geq 1$. Note that if $t \geq 2$, then $y_t < y_1 < b$, thus $b - y_t \geq 2$. Therefore, we have $a_1 > x_\ell > \dots > x_1 > y_1 > \dots > y_t$, and then $b$ is larger than $y_t$. If we look at the sequence $(\mathcal{D}' \ \mathcal{I}' \ \mathcal{A}')$ (reproducing the notation for $\pi$ from the proof of \Cref{lemma:beqc}), we can see that the first element after the maximal decreasing prefix is $b'+1$ if $b' \neq c'$, and $x_1'$ otherwise. Since in our above one-line form this first element is $b$, and $b - y_t \geq 2$, hence $b=x_1'$, $y_t=b'$, and $b'=c'$. (All elements before $y_t=b'$ are the $a'_1$ through $a'_{s'}$.)

            Therefore, from $b$ onwards, we must alternate between elements larger than $b'=y_t$ in increasing order (i.e. $x'_1$, $\dots$, $x'_{\ell'}$) and elements smaller than $b'=y_t$ in decreasing order (i.e. $y'_1$, $\dots$, $y'_{\ell'}$). This corresponds to, after $b$,  alternating between $y_i$'s and $a_j$'s, i.e. $b \ y_{t+1} \ a_s \ \dots \ y_\ell \ a_2$, as required. 
            
            If $t=1$ we need to be more careful. 
            
            If the term after $b$ is something smaller than $y_t < b$, then the same logic applies; $b$ must be $x_1'$ since if it were $b'+1$ then after it would need to follow something larger than it (either $x'_1$, if $c'=b'+1$, or $b'+2$ if not), and then we get the same alternating pattern required. 
            
            If it is instead larger than $b'=y_t$, the only elements left which are larger than $y_t$ are $a_2$ through $a_s$, so we know it must be $a_s$, since we can see from \Cref{thm:paradigm} that all elements larger than $b'$ in $\pi=(\mathcal{D}' \ \mathcal{I}' \ \mathcal{A}')$ must appear in increasing order. 
            
            If the term after $a_s$ is smaller than $b'=y_t$, then we must have $a_s=x'_1$ rather than $b'+1$, since after $b'+1$ would have to come something larger than it (either $x'_1$ or $b'+2$, again); hence we again end up alternating between $a_j$'s and $y_i$'s. 

            If the term after $a_s$ is larger than $b'=y_t$, then it is $a_{s-1}$ (again, since \Cref{thm:paradigm} tells us that the elements larger than $b'$ in $\pi=(\mathcal{D}' \ \mathcal{I}' \ \mathcal{A}')$ appear in increasing order). But now we can see that this increasing run of length at least $3$ must be the start of $b'$, $b'+1$, $\dots$, $c'$. Therefore, we will see an increasing sequence until $c'$, and then alternate between greater and lesser than $c'$ as $x'_1$, $y'_1$, $\dots$, $x'_{\ell'}$, $y'_{\ell'}$. Since elements larger and smaller than $b'$ are seen in increasing and decreasing order respectively, we can deduce that we must have exactly \[\pi=a_1 \ x_\ell \ \dots \ x_1 \ y_1 \ b \ a_s \ \dots \ a_{\ell+1} \ y_2 \ a_\ell \ y_3 \ \dots \ a_3 \ y_\ell \ a_2.\] However, we can see here that as $b \mapsto x_1$ and $a_s \mapsto b$, $a_s = b + 2$. So $(b', \dots, c')=(y_1, b)$, but then $b' \neq c'$, so we should have $x_1'=c'+1$, and here $x_1'=a_s=c'+2$, contradiction. Therefore we can discard this case. 
            
			\item (Pattern 2) We see $b$ immediately after $x_1$. 

            Consider the position of $a_s$, which we know to be the first $a_j$ we see after $b$, as it is the smallest. There are two subcases. 

            \begin{itemize}
                \item If it does not appear immediately after $b$, suppose we see $t$ $y_i$'s before $a_s$, i.e. the one-line form of $\pi$ begins \[a_1 \ x_\ell \ \dots \ x_1 \ b \ y_1 \ \dots \ y_t \ a_s.\] Then by similar logic to in Pattern 1, as $a_s$ is the first element after the decreasing prefix, and $a_s - y_t = (a_s-b) + (b-y_t) \geq 1 + 1 > 1$, we know that $b'=c'=y_t$, and $a_s=x'_1$. Therefore we must now alternate between $x'_i$ terms (the $a_j$'s in increasing order of size) and $y'_i$ terms (the remaining $y_i$'s in decreasing order of size). 
                \item If it does appear immediately after $b$, then suppose we see $t \geq 1$ $a_j$'s before $y_1$, i.e. the one-line form of $\pi$ begins \[a_1 \ x_\ell \ \dots \ x_1 \ b \ a_s \ \dots \ a_{s-t+1} \ y_1.\] Then as $a_s$ is the first element after the decreasing prefix, we know that $b'=b$. Now the maximal increasing sequence starting with $b'=b$ is $b'$, $\dots$, $c'$, $x'_1$; hence $x'_1=a_{s-t+1}$, and $y'_1=y_1$; after this we are again alternating between $x'_i$ terms (the remaining $a_j$'s in increasing order of size) and $y'_i$ terms (the remaining $y_i$'s in decreasing order of size). 
            \end{itemize}
		\end{itemize}

        We can see that in all cases and sub-cases where a valid $\pi$ may exist (i.e. whose existence is not disproven), the claim is true. 
	\end{proof}
	
	We can actually utilise the cases observed in the proof of \Cref{lemma:ya_alt} to pin down the precise structure of the elements of $\mathcal{G}_n$, where $n \geq 8$ (since we have already enumerated $\mathcal{F}_n$ for $n \leq 7$.) In what follows of this section, assume $n \geq 8$. 
	
	\begin{lemma}\label{lemma:deduce}
		Given a value of $\ell$ (in the notation of \Cref{thm:paradigm}) and a choice of Pattern 1 or Pattern 2 (as in the proof of \Cref{lemma:ya_alt}), there is at most one possible choice of permutation $\tau$, and hence at most one possible $\pi$. 
	\end{lemma}
	
	\begin{proof}
		Let us consider the first $\ell+1$ elements as per \Cref{corr:paradigm}. (We will assume $\ell \geq 1$, since we already saw that $\ell=0$ forces $\pi = n \ 1 \ 2 \ \iddots \ n-1$. We will also freely employ the notation of \Cref{thm:paradigm} First we will see $a_1=n-1$. Then we will see $x_\ell$ through to $x_2$ as the next $\ell-1$ elements (so if $\ell=1$ we see nothing in this part). Lastly, since we know $b=c$ by \Cref{lemma:beqc}, step 3 is skipped, and we see $x_1$. Since we know that $y_\ell \mapsto a_1$, and for $1 \leq i \leq \ell-1$, $y_i \mapsto x_{i+1}$, and $c \mapsto x_1$, this then tells us that the one-line form of $\pi$ (recall we view $\pi$ as a permutation of $\{2, 3, \dots, n-1\}$) has its first $\ell+1$ elements as $a_1 \ x_\ell \ \dots \ x_1$. Therefore, $\{2, 3, \dots, \ell+2\}$ is exactly $\{y_\ell, y_{\ell-1}, \dots, y_2, y_1, c\}$ in that order, by reading from the one-line notation. 
		
		Since we know by comparing the cardinalities of \[\{2, 3, \dots, n-1\} = (a_j)_{j=1}^s \cup \{b, b+1, \dots, c\} \cup (x_i)_{i=1}^\ell \cup (y_i)_{i=1}^\ell\] that $n-2=s+(c-b+1)+2\ell$, we hence see that $s=n-2\ell-3$. Recall that if the one-line notation ends in $r$ pairs ``$ya$'' (i.e. $y_{\ell-r+1} \ a_{r+1} \ y_{\ell-r+2} \ a_r \ \dots \ y_\ell \ a_2$, as $y_i$ appear in decreasing order of size and $a_j$ in increasing order of size by \Cref{corr:paradigm}), then $\min\{s-1, \ell\}=r$ by \Cref{lemma:ya_alt}. That is, if $s-1 \leq \ell$, then all $s-1$ values of $a_j$ that are not $a_1$ appear as the $a_{r+1}$ through to $a_2$, while if $\ell \leq s-1$, then all $\ell$ values of $y_i$ appear as the $y_r$ through to $y_1$. Therefore we have already locked in the last $2\min\{s-1, \ell\}$ items of the permutation, and in particular either all $y_i$'s or all $a_j$'s. For clarity, we will divide into three cases. 

        \begin{itemize}
            \item Case 1: $s-1 < \ell$, i.e. we have placed all $a_j$'s, and have an ``excess'' of $y_i$'s. If we are in Pattern 1, then we know that all excess $y_i$ appear before $b$, so the one-line form of $\pi$ is necessarily \[a_1 \ x_\ell \ \dots \ x_1 \ y_1 \ \dots \ y_{\ell-s+1} \ b \ y_{\ell-s+2} \ a_s \ \dots \ y_\ell \ a_2.\] If we are in Pattern 2, then we know that all excess $y_i$ appear after $b$ instead, so the one-line form of $\pi$ is necessarily \[a_1 \ x_\ell \ \dots \ x_1 \ b \ y_1 \ \dots \ y_{\ell-s+2} \ a_s \ \dots \ y_\ell \ a_2.\] 
            \item Case 2: $\ell < s-1$, i.e. we have placed all $y_i$'s, and have an ``excess'' of $a_j$'s. Notably, we cannot be in Pattern 1 (so there are in fact no candidate permutations if we elect to choose it). If we are in Pattern 2, then we know that all excess $a_j$ appear after $b$, so the one-line form of $\pi$ is necessarily \[a_1 \ x_\ell \ \dots \ x_1 \ b \ a_s \ \dots \ a_{\ell+2} \ y_1 \ a_{\ell+1} \ \dots \ y_\ell \ a_2.\] 
            \item Case 3: $\ell=s-1$. Then there is no excess of either, so we cannot be in Pattern 1, and are in fact in Pattern 2 with no $a_j$'s appearing immediately after $b$ but before the ``$ya$'' pairs. Hence, the one-line form of $\pi$ is exactly \[a_1 \ x_\ell \ \dots \ x_1 \ b \ y_1 \ a_s \ \dots \ y_\ell \ a_2.\] 
        \end{itemize}

        In each case, we know the positions of $a_1$, $\dots$, $a_s$, $b$, $x_1$, $\dots$, $x_\ell$, $y_1$, $\dots$, $y_\ell$. We know that \[a_1 \mapsto a_2 \mapsto \dots \mapsto a_s \mapsto b \mapsto x_1 \mapsto y_1 \mapsto \dots \mapsto x_\ell \mapsto y_\ell \mapsto a_1\] and so as the pre-images are $\{2, 3, \dots, n-1\}$, we can infer $\mathcal{D}$, $\mathcal{I}$, $\mathcal{A}$, so we know what $\pi$ would have to be. This is our desired unique possible candidate.

	\end{proof}

    \begin{lemma}\label{lemma:valid}
        Each permutation $\pi$ yielded by \Cref{lemma:deduce} is a cyclic permutation in $\mathcal{T}_n(132)$. 
    \end{lemma}

    \begin{proof}
        Let $\pi$ be such a permutation. Continuing on from the proof of \Cref{lemma:deduce}, the permutation $\pi$ is by construction equal to $(\mathcal{D} \ \mathcal{I} \ \mathcal{A})$. It therefore remains only to check that the conditions on these sequences enforced by \Cref{thm:paradigm} are satisfied (namely the order relations). This means verifying the following things:
        \begin{enumerate}[label=(\Roman*)]
             \item The sequence $(a_j)_{j=1}^s$ is decreasing. As they map to (in order) $a_2$, $\dots$, $a_s$, $b$, we need to check this latter sequence appears from right to left in the one-line form of $\pi$.
             \item The sequence $(x_i)_{i=1}^\ell$ is increasing. As they map to (in order) $y_1$, $\dots$, $y_\ell$, we need to check this latter sequence appears left to right in the one-line form of $\pi$. 
             \item The sequence $(y_i)_{i=1}^\ell$ is increasing. As they map to (in order) $x_2$, $\dots$, $x_\ell$, $a_1$, we need to check this latter sequence appears from left to right in the one-line form of $\pi$. 
             \item We have $y_1 < b < x_1$ (recall we established $\ell \geq 1$ at the beginning of \Cref{subsec:finish}). If $\ell\geq 2$, they map to (in order) $x_2$, $x_1$, $y_1$, which must appear from left to right in the one-line form of $\pi$. When $\ell=1$, they map to $a_1$, $x_1$, $y_1$ instead, which again must appear from left to right. 
             \item We have $a_1=n-1$. Since its image is $a_2$, we need $a_2$ to be last, which is clearly true in all cases in the proof of \Cref{lemma:deduce}, so this one is easily verified, and we need only focus on (I)-(IV). 
        \end{enumerate}
   
        We again divide into cases as per the proof of \Cref{lemma:deduce}; we will frequently refer to the order of terms in the one-line form of $\pi$ as deduced in the relevant case in the proof of \Cref{lemma:deduce}.

        \begin{itemize}
            \item Case 1 ($s-1 < \ell$), Pattern 1. Requirements (I), (II) and (III) are clear. For (IV), note that $x_2$ (when $\ell \geq 2$) and $a_1$ both lie left of $x_1$, which is left of $y_1$. 
            \item Case 1 ($s-1 < \ell$), Pattern 2. Requirements (I), (II), and (III) are clear. For (IV), again note that $x_2$ (when $\ell \geq 2$) and $a_1$ both lie left of $x_1$, which is left of $y_1$. 
            \item Case 2, Pattern 2 (Pattern 1 is not required as no candidate $\pi$ is yielded). Requirements (I), (II) and (III) are clear. Again, $x_2$ (when $\ell \geq 2$) and $a_1$ both lie left of $x_1$, which is left of $y_1$, verifying (IV). 
            \item Case 3 (necessarily Pattern 2). Again, (I), (II) and (III) are clear. Furthermore, $x_2$ (when $\ell \geq 2$) and $a_1$ both lie left of $x_1$, which is left of $y_1$, verifying (IV). 
        \end{itemize}

        Therefore in all cases we may apply \Cref{thm:paradigm} to ensure that $\pi \in \mathcal{T}_n(132)$.

    \end{proof}

    It remains to see whether such $\pi$ take the form $(n-1 \ n-3 \ \dots \ 3 \ n-2 \ 2)$. That is, the inferences of \Cref{lemma:deduce} must result in $a_1=n-1$, $a_2=n-3$, $x_\ell=n-2$, $y_\ell=2$, and $3$ as the term before $x_\ell$, which is either $y_{\ell-1}$ or $b$ since $b=c$ by \Cref{lemma:beqc} (we cannot yet know whether it is $y_{\ell-1}$ or $b$). What is remarkable is that if $a_2=n-3$, then all of the other conditions follow:
    \begin{enumerate}
        \item We already knew that $a_1=n-1$ in verifying \Cref{lemma:valid}. 
        \item The stipulations of \Cref{thm:paradigm} ensure that the only candidates for the second largest element of $\{2, 3, \dots, n-1\}$ are $a_2$ and $x_\ell$, so $n-2 \in \{a_2, x_\ell\}$. Since $a_2=n-3$ by assumption, $x_\ell=n-2$. 
        \item Therefore, $\ell \geq 1$ since $x_\ell$ exists. \Cref{thm:paradigm} then ensures that $y_\ell$ is the smallest element of $\{2, 3, \dots, n-1\}$, i.e. $2$. 
        \item \Cref{thm:paradigm} also ensures that the second smallest element of $\{2, 3, \dots, n-1\}$  (i.e. $3$) is $y_{\ell-1}$ if it exists, and $b$ if it does not; in either case it is the element immediately preceding $x_\ell$. 
    \end{enumerate}
    
    The derived sequence will have $a_2=n-3$ (the 3rd largest element of $\{2, 3, \dots, n-1\}$ exactly if whatever succeeds $a_2$ in $(\mathcal{D} \ \mathcal{I} \ \mathcal{A})$ (which will be $a_3$ if $s \geq 3$ and $b$ if $s=2$) is found 3rd from the end in the one-line form of $\pi$.

    We can see from the one-line forms found in \Cref{lemma:deduce} that if $s \geq 3$, then the third-last position contains $a_3$, as desired. We know that $s \geq 2$ from the beginning of \Cref{subsec:finish}, so the other possibility is $s=2$. When $s=2$ we check the one-line forms in \Cref{lemma:deduce}:
    \begin{itemize}
        \item Case 1, Pattern 1: $b$ is indeed in the third-last position. 
        \item Case 1, Pattern 2: The element in the third-last position is $y_{\ell-1}$ if $\ell \geq 2$. So this does not work unless $\ell=1$; if $\ell=1$, since $s=n-2\ell-3$, $n=7$. But we are only enumerating $\mathcal{G}_n$ for $n \geq 8$, so we can safely ignore this, and state that Pattern 2 is not valid with $s=2$. 
        \item Case 2: impossible, this requires $\ell = 0$ but we know $\ell \geq 1$. 
        \item Case 3: Then $\ell=1$, so we again get $n=7$. 
    \end{itemize}

    We can summarise: since Case 2 and Case 3 both force Pattern 2, we now just know that if the choice of $\ell$ leads to $s=2$, then we can only choose Pattern 1. In all other cases, our choice is valid and will result in a permutation in $\mathcal{G}_n$. 

    This is in fact enough to prove the following:
	
	\begin{lemma}\label{lemma:countg}
		For $n \geq 8$, we have \[g(n) = \begin{cases} 2r - 4 & n=3r \\ 2r-4 & n=3r+1 \\ 2r-3 & n=3r+2 \end{cases} \]
	\end{lemma}
	
	\begin{proof}
	Since the permutations generated by \Cref{lemma:deduce} (except for the note above) are exactly the permutations of $\mathcal{G}_n$ (since \Cref{lemma:valid} ensures they actually lie in $\mathcal{G}_n$ as well as being the only possibilities), it suffices to calculate how many permutations arise, i.e. which values of $\ell$ are valid for which pattern.
	
	In both patterns, the number of $a_j$ which appear after $b$ (i.e. all but one) is equal to $(n-2) - 2\ell - 2$ ($\ell$ pairs $(x_i, y_i)$, $b$, $a_1$ are removed). If we choose pattern 1, then the number of $a_j$ appearing after $b$ must be at least $1$ and at most $\ell-1$ (i.e. the number of $y_i$), because for pattern 1 to hold there must be a surplus of $y_i$ (or else it is dot-point 2!), giving the inequality $1 \leq n - 2\ell - 4 \leq \ell - 1$. If we are in pattern 2 instead then it must be at least $2$ (since $s-1 \geq 2$), but it is not bounded from above, i.e. we just know $n-2\ell-4 \geq 2$.  By \Cref{lemma:valid} and the discussion preceding this lemma, if the values can be set up to yield a candidate sequence (and the above calculations yield necessary and sufficient conditions), then the resulting permutation is valid, so we need only enumerate the number of ways to select parameters in this fashion. 
	
	To get an answer for a given $n$, we simply rearrange for $\ell$: in pattern 1, we get $\ell \in \left[\frac{n-3}3, \frac{n-5}2\right]$ and in pattern 2 we get $\ell \in \left[1, \frac{n-6}2\right]$. By delineating into cases modulo $3$, i.e. $n=3r$, $n=3r+1$, $n=3r+2$, we can compute $g(3r)=2r-4$, $g(3r+1)=2r-4$ and $g(3r+2)=2r-3$ respectively, as claimed. 
	\end{proof}
	
	\begin{theorem}
		For $n \geq 2$, we have \[t_n^2(132) = \begin{cases} r^3 + 3r^2 + 2r-1 & n=3r \\ r^3 + 4r^2 + 4r & n=3r+1 \\ r^3 + 5r^2 + 7r + 2 & n=3r+2\end{cases}\]
	\end{theorem}	
	
	\begin{proof} 
		At the end of \Cref{subsec:statisticm}, we established that $f(2)=1$, $f(3)=2$, $f(4)=3$, $f(5)=5$, $f(6)=7$, $f(7)=8$, and that for $n \geq 8$, $f(n) = f(n-3) + 5 + g(n)$. Using the values for $g(n)$ established in \Cref{lemma:countg}, a short induction yields that \[f(n) = \begin{cases} r^2 + 2r - 1 & n=3r \\ r^2 + 2r & n = 3r+1 \\ r^2 + 3r + 1 & n=3r+2 \end{cases}\]

	We now recall that at the beginning of \Cref{subsec:rightcase} we established that $t_n^2(132) = t_{n-1}^2(132) + f(n) + 1$; we note that it is straightforward to establish $t_2^2(132) = 2$ and $t_3^2(132) = 5$. Using the above values of $f(n)$, a short induction yields that \[t_n^2(132) = \begin{cases} r^3 + 3r^2 + 2r-1 & n=3r \\ r^3 + 4r^2 + 4r & n=3r+1 \\ r^3 + 5r^2 + 7r + 2 & n=3r+2 \end{cases}\]
	\end{proof}
	\section*{Acknowledgements}
	I would like to thank Dr. Nick Beaton for assistance with exploring this problem and for making many helpful suggestions about writing and style, without whom I could not have completed this. I was supported by the Mathematics and Statistics Vacation Scholarships Program 2025--26. 
	
	\bibliographystyle{plainurl}
    \bibliography{poster}

@misc{fundamental,
      title={Pattern avoidance and the fundamental bijection}, 
      author={Kassie Archer and Robert P. Laudone},
      year={2024},
      eprint={2407.06338},
      archivePrefix={arXiv},
      primaryClass={math.CO},
      url={https://arxiv.org/abs/2407.06338}, 
}

@misc{cyclic,
      title={Cyclic permutations avoiding patterns in both one-line and cycle forms}, 
      author={Kassie Archer and Ethan Borsh and Jensen Bridges and Christina Graves and Millie Jeske},
      year={2024},
      eprint={2312.05145},
      archivePrefix={arXiv},
      primaryClass={math.CO},
      url={https://arxiv.org/abs/2312.05145}, 
}

@book{stanley,
      title={Enumerative Combinatorics Volume 1 Second Edition},
      author={R.P. Stanley},
      year={2011},
      publisher={Cambridge Studies in Advanced Mathematics},
}

\end{document}